\documentclass[12pt,a4paper]{amsart}
\usepackage[utf8]{inputenc}
\usepackage[T1]{fontenc}
\usepackage{beton,concmath,ccfonts}
\usepackage{amsmath}
\usepackage{amssymb}
\usepackage{amsthm} 

\usepackage{mathabx} 
\usepackage{mathrsfs} 

\usepackage[shortlabels]{enumitem} 
\setlist{leftmargin=0px,itemindent=20px}

\usepackage{footnote}

\usepackage{mathtools} 

\usepackage{graphicx}

\usepackage{bussproofs} 

\usepackage{tablefootnote} 

\usepackage{tikz-cd} 
\tikzcdset{row sep/normal=3.6em, column 
	sep/normal=3.6em}
\tikzcdset{every label/.append style = {font = \small}}

\newtheorem{theorem}{Theorem}[section]
\newtheorem{proposition}[theorem]{Proposition}
\newtheorem{lemma}[theorem]{Lemma}

\theoremstyle{definition}
\newtheorem{definition}[theorem]{Definition}
\newtheorem{example}[theorem]{Example}
\newtheorem{examples}[theorem]{Examples}

\newtheorem{remark}[theorem]{Remark} 
\newtheorem{notation}[theorem]{Notation}
\newtheorem{assumption}[theorem]{Assumption}
\newtheorem{corollary}[theorem]{Corollary}
\newtheorem{construction}[theorem]{Construction}

\usepackage{newmacros}

\usepackage[english]{babel}

\newsavebox{\InnerDiagram}
\newcommand{\omegabasic}{{basic }}

\usepackage[colorlinks,pageanchor=true,citecolor=blue]{hyperref}
\begin{document}
	
	\title[Basic Varieties of Ordered Algebras]{Basic Varieties of Ordered Algebras}
	\author{J.~Adámek}
	\address{Institut f\"{u}r Theoretische Informatik, Technische Universit\"{a}t Braunschweig, Germany}
	\address{Department of Mathematics, Faculty of Electrical Engineering, Czech Technical University
		in Prague, Czech Republic}
	\email{j.adamek@tu-bs.de}
	\author{M.~Dostál}
	\author{J.~Velebil}
	\address{Department of Mathematics, Faculty of Electrical Engineering, Czech Technical University
		in Prague, Czech Republic}
	\email{$\{$dostamat,velebil$\}$@fel.cvut.cz}
	
	\begin{abstract}
	For finitary ordered algebras, varieties (presented by inequations between terms) can naturally be viewed in two ways: `term' refers to an element of a free algebra either on a set, or on a poset, of variables.
	In the first interpretation, varieties are known to correspond bijectively to strongly finitary monads on $\Pos$.
	In the latter one, we speak about \emph{basic} varieties. We prove that they correspond to enriched finitary monads preserving epimorphisms.
	
	In both cases, varieties of ordered algebras are also characterized as poset-enriched categories with a `suitable' generator, which satisfy a simple condition corresponding to effectivity of congruences in the ordinary case.
	\end{abstract}
	
	\maketitle
	
	\section{Introduction}
	\label{sec:intro}
	
	Classical varieties of algebras of a (finitary) signature were characterized by Linton~\cite{linton:equational-theories} as precisely the monadic categories over $\Set$ for finitary monads.
	In the famous thesis of Lawvere~\cite{lawvere:thesis} they were also abstractly characterized as the categories with effective congruences and a \emph{varietal generator}.
	This means an abstractly finite, regularly projective strong generator.
	The aim of our paper is to provide the corresponding characterizations for varieties of ordered algebras.
	Whereas classical varieties use equations between terms (over a finite set of variables), in case of ordered algebras we use inequations between terms.
	These terms can be formed over finite sets of variables, then we speak about \emph{varieties} of ordered algebras.
	Or over finite posets of variables, and we speak about \emph{\omegabasic varieties} of ordered algebras.
	This terminology stems from a series of articles on algebras on metric spaces due to Mardare et al.~\cite{mpp16,mpp17}, where varieties are presented by $\eps$-equations between terms for real numbers $\eps \geq 0$, see~Remark~\ref{rem:not-ineq} below.
	
	Varieties of ordered algebras are known to correspond bijectively to the strongly finitary monads introduced by Kelly and Lack~\cite{kelly+lack:strongly-finitary}, which can be characterized as the enriched finitary monads preserving reflexive coinserters, see~\cite{kurz+velebil} and~\cite{adv:ordered-algebras}.
	We now prove that the monads corresponding to \omegabasic monads are the enriched finitary monads preserving epimorphisms (Corollary~\ref{cor:vars-mons}).
	This is analogous to the characterization of monads corresponding to finitely basic varieties of algebras in the category of ultrametric spaces in~\cite{adamek:quantitative-vars}: they are the enriched monads preserving surjective morphisms.
	
	For an abstract characterization of varieties of ordered algebras one works with categories enriched over $\Pos$ (the cartesian closed category of posets), and uses the following concepts of $\Pos$-congruence and $\Pos$-regular epimorphism.
	The concept of \emph{$\Pos$-congruence}, corresponding to congruence in ordinary categories, was introduced for order-enriched categories by V.~ Aravantinos-Sotropoulos~\cite{AS} (who called it a congruence).
	Morphisms that are coinserters of reflexive parallel pairs are called \emph{$\Pos$-regular epimorphisms}.
	The main result of~\cite{adamek+rosicky:vars-ord-algs} and~\cite{adamek:cats-vars-class-or-ord-algs} is that varieties of ordered algebras are, up to equivalence, precisely the order-enriched categories with effective $\Pos$-congruences and a \emph{$\Pos$-varietal generator}.
	This means an abstractly finite, strong generator that is $\Pos$-regularly projective: its hom-functor preserves $\Pos$-regular epimorphisms.
	
	We now characterize \omegabasic varieties completely analogously by introducing, for a given $\Pos$-varietal generator $G$, the concept of a $G$-$\Pos$-congruence: this is a $\Pos$-congruence whose coinserter is mapped by the hom-functor of $G$ to a pure epimorphism in $\Pos$.
	Then \omegabasic varieties are, up to equivalence, precisely the order-enriched categories with a $\Pos$-varietal generator $G$ and effective $G$-$\Pos$-congruences (Theorem~\ref{thm:main}).
	
	\subsection*{Related work}
		
	Monadic categories over $\Pos$ for enriched finitary monads preserving epimorphisms have been characterized as certain varieties of ordered algebras by Rosický~\cite{rosicky:discr-eq-ths} (Theorem~4.5 and Example~4.3~(1)).
	His syntax of inequations is different from ours.
	$\Pos$-congruences are called congruences in~\cite{AS} and subcongruences in~\cite{adamek:cats-vars-class-or-ord-algs} and~\cite{adamek+rosicky:vars-ord-algs}. We believe that, althgough $\Pos$-congruence is a bit longer, this terminology makes the idea clearer. Analogously, $\Pos$-regular epimorphisms are called subregular in~\cite{adamek:cats-vars-class-or-ord-algs} and~\cite{adamek+rosicky:vars-ord-algs}.
	
	There are four natural ways of generalizing classical varieties	(of algebras over $\Set$) to order-enriched algebras.
	We indicate them in the table below.
	In each case the corresponding monads on the category $\Pos$ were characterized.
	The most general are the varieties corresponding to finitary enriched monads: it follows from the paper of Kelly and Lack~\cite{kelly+lack:strongly-finitary} that these varieties use \emph{ordered} signatures and equations between terms formed over finite posets of variables.
	The next concept are the basic varieties studied in the present paper: the signature is not ordered, but the variables carry an order, and we use inequations between terms; the corresponding monads are the strongly finitary ones preserving epimorphisms.
	Strongly finitary monads in general correspond to classes of ordered algebras presented by inequations	using non-ordered variables, as proved in~\cite{kurz+velebil} and~\cite{adv:ordered-algebras}.
	Whereas by using a presentation by equations, the corresponding monads are the extensions of monads over $\Set$ that are strongly finitary, see~\cite{adv:ordered-algebras}.
	
	\begin{center}
		A classification of varieties of ordered algebras
	\begin{tabular}{|c|c|c|}
		\hline
		Presented by inequalities & Enriched monads  & References \\
		\hline
		\hline
		\begin{tabular}{@{}c@{}}arities: finite posets \\ terms: over finite posets\end{tabular}
		& finitary & \cite{kelly+lack:strongly-finitary} \\
		\hline
		\begin{tabular}{@{}c@{}}arities: finite sets \\ terms: over finite posets\end{tabular}
		& \begin{tabular}{@{}c@{}}strongly finitary\\ preserving epis\end{tabular}
		& Corollary~\ref{cor:vars-mons} and~\cite{rosicky:discr-eq-ths} \\
		\hline
		\begin{tabular}{@{}c@{}}arities: finite sets \\ terms: over finite sets\end{tabular}
		& strongly finitary
		& \cite{kurz+velebil} and~\cite{adv:ordered-algebras} \\
		\hline
		\begin{tabular}{@{}c@{}c@{}}arities: finite sets \\ terms: over finite sets \\ + just equations \end{tabular}
		&
		\begin{tabular}{@{}c@{}c@{}}strongly finitary \\ extensions of \\ monads on $\Set$ \end{tabular}
		& \cite{adv:ordered-algebras} \\
		\hline
	\end{tabular}
	\end{center}

	\section{Basic Varieties}
	\label{sec:omega-varieties}
	
	We introduce \omegabasic varieties of ordered algebras and prove that they have the form $\Pos^\Tmon$ for finitary enriched monads $\Tmon$ preserving epimorphisms.
	
	\begin{assumption}
	\label{ass:fin-sig}
	Throughout the paper a finitary signature
	\[
	\Sigma = (\Sigma_n)_{n \in \Nat}
	\]
	is given, where $\Sigma_n$ is the set of all $n$-ary operation symbols.
	\end{assumption}

	\begin{notation}
	\label{not:pos-alg}
	$\SigmaPos$ denotes the category of ordered $\Sigma$-algebras with monotone operations.
	Morphisms are the monotone homomorphisms.

	The forgetful functor is denoted by
	\[
	U_\Sigma : \SigmaPos \to \Pos.
	\]
	The underlying set of a poset $P$ is denoted by $|P|$.
	\end{notation}
	
	\begin{remark}
	\label{rem:free-alg}
	
	\begin{enumerate}
		\item 
		The left adjoint of $U_\Sigma$, denoted by
		\[
		F_\Sigma : \Pos \to \SigmaPos
		\]
		assigns to every poset $P$ the free algebra on $P$.
		Its elements are, as in classical universal algebra, the terms in variables from $|P|$.
		The universal map $\eta_P : P \to U_\Sigma F_\Sigma P$ is the inclusion map.
		
		In order to describe the order of $F_\Sigma P$, let us call two terms $t$ and $s$ \emph{similar} if we can get $s$ from $t$ by renaming some variables.
		(Thus all pairs of variables are similar.)
		For composite terms, similarity implies that they have the same main operation symbols.
		The order of $F_\Sigma P$ is defined by induction on the complexity of the terms: we define
		\begin{center}
			$t \leq s$ in $F_\Sigma P$
		\end{center}
		iff
		\begin{enumerate}[(i)]
			
			\item $t$, $s$ are variables and $t \leq s$ in $P$, or
			
			\item $t = \sigma(t_i)_{i < n}$ and $s = \sigma(s_i)_{i < n}$ for some $\sigma \in \Sigma_n$ and some $n$-tuples of terms $t_i \leq s_i$ ($i < n$).
			
		\end{enumerate}
	
		\item
		Given an algebra $A$ in $\SigmaPos$ and a monotone interpretation of variables $f : P \to U_\Sigma A$, the corresponding homomorphism
		\[
		f^\sharp : F_\Sigma P \to A
		\]
		is defined by induction: $f^\sharp(t) = f(t)$, if $t \in P$, and $f^\sharp(\sigma(t_i)_{i < n}) = \sigma_A(f^\sharp(t_i))_{i < n}$.
		It is easy to verify that $f^\sharp$ is the unique monotone homomorphism extending $f$.
	\end{enumerate}
	\end{remark}
		
	\begin{definition}
	\label{def:omega-ineq}
	A \emph{\omegabasic inequation} is an expression
	\[
	P \vdash t \leq s
	\]
	where $P$ is a finite poset, and $t$, $s$ are terms in $T_\Sigma P$.
	In case $P$ is a discrete poset, we just write $t \leq s$.
	
	An ordered algebra \emph{satisfies} $P \vdash t \leq s$ if for every monotone interpretation $f : P \to U_\Sigma A$ we have $f^\sharp(t) \leq f^\sharp(s)$.
	\end{definition}
	
	\begin{remark}
	\label{rem:not-ineq}
	\begin{enumerate}

		\item The name `\omegabasic inequation' stems from papers on quantitative algebras~\cite{mpp16,mpp17}, which in place of $\Pos$ work within the category of metric spaces.
		In those papers a slightly distinct syntax is used.
		It corresponds to the following syntax of basic inequations:
		suppose that the set of all comparable pairs in $P$ is given by $(x_i, y_i)$ for $i = 0, \dots, k - 1$.
		Then in place of $P \vdash t \leq s$ we can write
		\[
		x_0 \leq y_0, \dots, x_{k-1} \leq y_{k-1} \vdash t \leq s.
		\]
		We prefer our more compact syntax; however, in concrete examples the latter one is also useful.

		\item We write $P \vdash t = s$ for the conjunction of $P \vdash t \leq s$ and $P \vdash s \leq t$.

	\end{enumerate}
	\end{remark}
	
	\begin{definition}
	\label{def:omega-var}
	A \emph{\omegabasic variety} of ordered algebras is a full subcategory of $\SigmaPos$ presented by a set of \omegabasic inequations.
	
	In the special case of basic inequation $t \leq s$ (all the posets $P$ are discrete) we speak about \emph{varieties} of ordered algebras.
	\end{definition}
	
	\begin{example}
	\label{ex:vars}
	\begin{enumerate}

		\item 
		The variety of ordered monoids is given by the usual signature (of one binary symbol and one nullary symbol, $e$) and the usual equations.
		
		The variety of ordered monoids with the bottom element $e$ is presented by adding the inequation
		\[
		e \leq x.
		\]
		
		\item 
		The \omegabasic variety of ordered monoids satisfying commutativity for all comparable pairs is presented by the \omegabasic inequation
		\[
		x \leq y \vdash xy \leq yx.
		\]
		
		\item 
		For the empty signature, $\Pos$ is the category of algebras.
		The \omegabasic variety presented by
		\[
		x \leq y \vdash x = y
		\]
		is $\Set$, the full subcategory of (discretely ordered) sets.
		
		Let us stress that $\Set$ is \emph{not} a variety in $\Pos$.
		Varieties are namely closed under homomorphic images~\cite{adv:ordered-algebras}, and $\Set$ is not closed under them: consider $\id_X : (X,=) \to (X,\leq)$, where $\leq$ is not discrete.
				
	\end{enumerate}
	\end{example}
	
	Throughout our paper we work with \emph{enriched categories} over $\Pos$ (cartesian closed), shortly, order-enriched categories.
	This means that hom-sets are partially ordered so that composition is monotone.
	\emph{Enriched functors} are functors $F : \K \to \LL$ between enriched categories that are locally monotone: given a parallel pair $f \leq g$ in $\K$, it follows that $Ff \leq Fg$ in $\LL$.
	Enriched natural transformations are just the ordinary ones.

	\begin{example}
	\label{ex:enrich}
	\begin{enumerate}
		
		\item $\SigmaPos$ is enriched by taking the pointwise order for parallel homomorphisms.
		Every \omegabasic variety is then enriched by the inherited ordering.
		
		\item The free-algebra functor $F_\Sigma: \Pos \to \SigmaPos$ is enriched.
		Indeed, given $f \leq g : P \to Q$ in $\Pos$, for every term $t \in T_\Sigma P$ we have $F_\Sigma f(t) \leq F_\Sigma g(t)$.
		This is easy to prove by induction on the complexity of $t$:
		in case $t$ is a variable, this is our assumption $f(t) \leq g(t)$.
		If $t = \sigma(t_i)_{i < n}$ and $F_\Sigma f(t_i) \leq F_\Sigma g(t_i)$ holds for all $i < n$, then the fact that $\sigma_{F_\Sigma Q}$ is monotone implies
		\[
		T_\Sigma f(\sigma_{F_\Sigma P}(t_i)) = \sigma_{F_\Sigma Q}(T_\Sigma f(t_i)) \leq \sigma_{F_\Sigma Q}(T_\Sigma g(t_i)) = T_\Sigma g(\sigma_{F_\Sigma P}(t_i)).
		\]
		
	\end{enumerate}
	\end{example}
	
	\begin{remark}
	\label{rem:forg-creat}
	\begin{enumerate}
		
		\item
		The forgetful functor $U_\Sigma : \SigmaPos \to \Pos$ creates products.
		Indeed, given algebras $A_i$ ($i \in I$), put $P = \prod_{i \in I} (U_\Sigma A_i)$.
		Then $P^n = \prod_{i \in I} (U_\Sigma A_i^n)$, thus, there is a unique $\Sigma$-algebra $A = (P,(\sigma_P))$ making the projections $\pi_i : P \to U_\Sigma A_i$ homomorphisms: given $\sigma \in \Sigma_n$, from $\pi_i \comp \sigma_P = \sigma_{A_i} \comp (\pi_i)^n$ for all $i \in I$ we conclude that $\sigma_P = \langle \sigma_{A_i} \comp (\pi_i)^n \rangle_{i \in I}$.
		It is easy to see that $A$ is then a product in $\SigmaPos$ with projections $\pi_i$ ($i \in I$).
		It follows that products in $\Sigma\text{-}\Pos$ are conical: for every parallel pair $u,v: X \to P$ with $\pi_i \comp u \leq \pi_i \comp v$ ($i \in I$) we get $u \leq v$.
		
		\item More generally, the forgetful functor $U_\Sigma$ creates all weighted limits, one just uses the fact that $n$-th powers commute with weighted limits.
		
	\end{enumerate}
	\end{remark}
	
	\begin{definition}
	\label{def:sub-im}
	Given an ordered algebra $A$, by a \emph{subalgebra} is meant an algebra $B$ with a monomorphisms $m : B \to A$ in $\SigmaPos$ carried by an order-embedding ($x \leq y$ holds in $B$ iff $m(x) \leq m(y)$ holds in $A$).
	
	A \emph{homomorphic image} of $A$ is an algebra $B$ for which a surjective homomorphism $h : A \to B$ exists.
	\end{definition}
	
	\begin{theorem}[\cite{adamek+rosicky:vars-ord-algs}]
	\label{thm:birk}
	A full subcategory of $\SigmaPos$ is a variety iff it is closed under products, subalgebras, and homomorphic images.
	\end{theorem}
	
	In contrast, \omegabasic varieties are not closed under homomorphic images in general (Example~\ref{ex:vars}~(3)).
	One needs the following stronger concept:
	
	\begin{definition}[\cite{adamek+rosicky:pure-morphisms}]
	\label{def:pure-epi}
	A morphism $e : A \to B$ in a locally finitely presentable category is a \emph{pure epimorphism} if in every commutative square
	\begin{equation}
	\label{cd:square}
	\tag{2.1    }
	\begin{tikzcd}
	A_0 \ar[r, "e_0"] \ar[d, swap, "a"] & B_0 \ar[d, "b"] \\
	A \ar[r, swap, "e"] & B
	\end{tikzcd}
	\end{equation}
	with $A_0$ and $B_0$ finitely presentable, then $b$ factorizes through $e$:
	\[
	\begin{tikzcd}
	& B_0 \ar[d, "b"] \ar[ld, swap, "\exists"] \\
	A \ar[r, swap, "e"] & B
	\end{tikzcd}
	\]
	\end{definition}
	
	It is easy to see that the following implications hold:
	\begin{center}
	split epimorphism $\Rightarrow$ pure epimorphism $\Rightarrow$ strong epimorphism.
	\end{center}
	
	\begin{proposition}
	\label{prop:pure-char}
	For a morphism $e : A \to B$ in $\Pos$ the following properties are equivalent:
	\begin{enumerate}
	
		\item $e$ is a pure epimorphism.
		
		\item Finite posets $M$ are $e$-projective: all morphisms $M \to B$ factorize through $e$:
		\[
		\begin{tikzcd}
		& M \ar[ld, swap, "\exists"] \ar[rd, "\forall"] & \\
		A \ar[rr, swap, "e"] & & B
		\end{tikzcd}
		\]
		
		\item Given a finite subposet $B_0 \subseteq B$, then $e$ restricts to an isomorphism $e_0 : A_0 \xrightarrow{\sim} B_0$ for some subposet $A_0 \subseteq A$.
		
	\end{enumerate}
	\end{proposition}
	
	\begin{proof}
	\begin{description}
	
	\item[(2) $\rightarrow$ (3)]
	For the inclusion map $b : B_0 \hookrightarrow B$ there is a factorization $f$ through $e$:
	\[
	\begin{tikzcd}
	A_0 \ar[d, swap, "a"] & B_0 \ar[l, swap, "\ol{e}_0"] \ar[ld, swap, "f"] \ar[d, "b"] \\
	A \ar[r, swap, "e"] & B
	\end{tikzcd}
	\]
	Let $a : A_0 \hookrightarrow A$ be the subposet on the image of $f$, then we have a surjective morphism $\ol{e}_0$ with
	\[
	f = a \comp \ol{f}_0.
	\]
	But $\ol{e}_0$ is also a strong monomorphism because $b$ is, and $b = (e \comp a) \comp \ol{e}_0$.
	Thus, $\ol{e}_0$ is invertible, and its inverse $e_0 : A_0 \xrightarrow{\sim} B_0$ is the desired isomorphism.
	
	\item[(3) $\rightarrow$ (1)]
	Given a square~\eqref{cd:square}, factorize the morphism $b: B_0 \to B$ as a surjective morphism $k$ followed by a subposet embedding $b'$:
	\[
	\begin{tikzcd}[column sep=small, row sep=small]
	A_0 \ar[rrr, "e_0"] \ar[dd, swap, "a"] & & & B_0 \ar[dd, "b"] \ar[dl, swap, "k"] \\
	& A_0' \ar[r, "e_0'"] \ar[dl, "a'"] & B_0' \ar[dr, swap, "b'"] &  \\
	A \ar[rrr, swap, "e"] & & & B
	\end{tikzcd}
	\]
	Choose an isomorphism $e_0' : A_0' \to B_0'$ with $b' \comp e_0' = e \comp a'$, where $a' : A_0' \to A$ is a subposet embedding.
	Then $b$ factorizes through $e$:
	\[
	b = b' \comp k = e \comp a' \comp (e_0')^{-1} \comp k.
	\]
	
	\item[(1) $\rightarrow$ (2)]
	Apply Definition~\ref{def:pure-epi} to $A_0 = \emptyset$.
	
	\end{description}
	\end{proof}
	
	A \emph{pure homomorphic image} of an algebra $A$ is a homomorphism $e : A \to C$ carried by a pure epimorphism $e$ in $\Pos$.
	
	\begin{proposition}
	\label{prop:omega-clos}
	Every \omegabasic variety is closed in $\SigmaPos$ under products, subalgebras, and pure homomorphic images.
	\end{proposition}
	
	\begin{proof}
	Given a \omegabasic inequation $P \vdash t \leq s$, we verify that the class $\Vvar$ of all algebras satisfying it is closed under the three constructions mentioned.
	\begin{description}

	\item[Products]
	Let $A = \prod_{i \in I} A_i$ be a product in $\SigmaPos$.
	That is, a cartesian product with the order and the operations defined coordinate-wise.
	Every interpretation $f : P \to U_\Sigma A$ has the form $f = \langle f_i \rangle_{i \in I}$ for interpretations $f_i : P \to A_i$.
	Assuming $A_i \in \Vvar$, we have $f_i^\sharp(t) \leq f_i^\sharp(s)$.
	Now $\langle f_i^\sharp \rangle : P \to A$ satisfies $\langle f_i^\sharp \rangle(t) \leq \langle f_i^\sharp \rangle(s)$.
	And, since operations of $A$ are coordinate-wise defined, we have $f^\sharp = \langle f_i^\sharp \rangle$, which proves $A \in \Vvar$.
	
	\item[Subalgebras $m : B \to A$]
	Every interpretation $f: P \to B$ yields an interpretation $m \comp f : P \to B$.
	Since $m$ is a homomorphism, the following triangle commutes:
	\[
	\begin{tikzcd}[]
	& T_\Sigma P \ar[ld, swap, "f^\sharp"] \ar[rd, "(m \comp f)^\sharp"] & \\
	B \ar[rr, swap, "m"] & & A
	\end{tikzcd}
	\]
	Assuming $A \in \Vvar$, we have
	\[
	m \comp f^\sharp(t) \leq m \comp f^\sharp(s).
	\]
	Since $m$ is an order-embedding, this implies $f^\sharp(t) \leq f^\sharp(s)$.
	Thus $B \in \Vvar$.
	
	\item[Pure homomorphic images $e : A \to C$]	
	For every interpretation $f : P \to C$ there exists, by (2) in Proposition~\ref{prop:pure-char}, an interpretation $g : P \to A$ with $f = e \comp g$.
	Since $e$ is a homomorphism, we have $f^\sharp = e \comp g^\sharp$.
	Assuming $A \in \Vvar$, we get $g^\sharp(t) \leq g^\sharp(s)$.
	Hence $f^\sharp(t) \leq f^\sharp(s)$, proving that $C \in \Vvar$.

	\end{description}
	\end{proof}
	
	\begin{corollary}
	\label{cor:omega-refl}
	Every \omegabasic variety $\Vvar$ is a reflective subcategory of $\SigmaPos$ with surjective reflections.
	It has free algebras: the forgetful functor $U_\Vvar : \Vvar \to \Pos$ has an enriched left adjoint $F_\Vvar$.
	\end{corollary}
	
	\begin{proof}
	This is true for $\Vvar = \SigmaPos$ (Example~\ref{ex:enrich}).
	The category $\SigmaPos$ is complete (Remark~\ref{rem:forg-creat}) and has a factorization system ($\EE$,$\MM$) with
	\begin{center}
		$\EE$ = surjective homomorphisms
	\end{center}
	and
	\begin{center}
		$\MM$ = subalgebra embeddings.
	\end{center}
	It is obviously cowellpowered with respect to $\EE$.
	
	The embedding $E : \Vvar \to \SigmaPos$ preserves products and subalgebras.
	Thus, $\Vvar$ is reflective with all reflection morphisms surjective (\cite{adamek+herrlich+strecker}, Theorem~16.8).
	Moreover, the reflector $R$ is enriched: given homomorphisms $f_0 \leq f_1 : A \to B$, we have commutative squares
	\[
	\begin{tikzcd}
		A \ar[r, "f_i"] \ar[d, swap, "\eps_A"] & B \ar[d, "\eps_B"] \\
		REA \ar[r, swap, "REf_i"] & REB
	\end{tikzcd}
	\]
	for $i = 0, 1$.
	The counit $\eps_A : A \to REA$ is surjective, since $\Vvar$ is closed under subalgebras.
	Thus from
	\[
	REf_0 \comp \eps_A = \eps_B \comp f_0 \leq \eps_B f_1 = REf_1 \comp \eps_A
	\]
	we derive $REf_0 \leq REf_1$, as desired.
	
	Consequently, $U_\Vvar$ has the enriched left adjoint
	\[
	F_\Vvar = R \comp F_\Sigma.
	\]	
	\end{proof}

	\begin{corollary}
	\label{cor:omega-cot}
	Every \omegabasic variety is closed under cotensors in $\SigmaPos$.
	\end{corollary}
	
	Recall that a cotensor $P \cotensor A$ of an algebra $A$, where $P$ is a poset, is an algebra with order-isomorphisms
	\[
	\AxiomC{$X \to P \cotensor A$}
	\UnaryInfC{$P \to \SigmaPos(X,A)$}
	\DisplayProof
	\]
	natural in $X \in (\SigmaPos)^\op$.
	Shortly: the right adjoint of the contravariant hom-functor of $A$ is denoted by $(\blank) \cotensor A$.
	We can describe $P \cotensor A$ as a subalgebra of the power $A^{|P|}$ (of all $|P|$-tuples in $A$): the subset of all tuples which yield a monotone map from $P$ to $A$ is closed under operations.
	The resulting subalgebra of $A^{|P|}$ is $P \cotensor A$.

	Since \omegabasic varieties are closed under powers and subalgebras, they are closed under cotensors.
	
	\begin{corollary}
	\label{cor:omega-clos-w}
	Every \omegabasic variety is closed under weighted limits in $\SigmaPos$.
	\end{corollary}
	
	Using the closure under products and subalgebras, hence under (conical) limits (Remark~\ref{rem:forg-creat} (1)), this follows from~\cite{kelly:book}, Theorem~3.73, due to Corollary~\ref{cor:omega-cot}.
	
	\begin{notation}
	\label{not:var-mon}
	We denote by $\Tmon_\Vvar$ the monad given by $F_\Vvar \adj U_\Vvar$.
	\end{notation}
	
	\begin{example}
	\label{ex:subker}
	\emph{$\Pos$-kernel pairs} are weighted limits corresponding to kernel pairs in ordinary categories: the $\Pos$-kernel pair of $f : X \to Y$ is a universal pair $r_0, r_1 : E \to X$ with respect to $f \comp r_0 \leq f \comp r_1$.
	To present it as a weighted limit, for the poset $\Two = \{ 0, 1 \}$ with $0 \leq 1$ we use the weight $W : \D \to \Pos$ where $\D$ is a cospan to which $W$ assigns the inclusion maps into $\Two$:
	\begin{lrbox}{\InnerDiagram}
		\begin{tikzcd}[row sep=small]
		1 \ar[d, no head] \\
		0
		\end{tikzcd}
	\end{lrbox}
	\[
	\begin{tikzcd}[row sep=small, column sep=small]
	\bullet \ar[rd] & & \bullet \ar[ld] \\
	& \bullet &
	\end{tikzcd}
	\xmapsto{W}
	\begin{tikzcd}[row sep=small, column sep=small]
	\{ 0 \} \ar[rd, hook] & & \{ 1 \} \ar[ld, hook] \\
	& \Two &
	\end{tikzcd}
	\]
	Thus \omegabasic varieties are closed under $\Pos$-kernel pairs.
	\end{example}
	
	The following supplements Proposition~\ref{prop:pure-char}.
	
	\begin{proposition}
	\label{prop:pure-homs}
	A morphism $e: A \to B$ in $\Pos$ is a pure epimorphism iff its $\Pos$-kernel pair is preserved by all hom-functors of finite posets.
	\end{proposition}
	
	\begin{proof}
	\begin{description}
	
	\item[Necessity]
	Let $r_0, r_1 : R \to A$ be the $\Pos$-kernel pair of a pure epimorphism $e$.
	Given a morphism $f : [M, A] \to C$, $M$ finite, with $f \comp [M, r_0] \leq f \comp [M, r_1]$, that is
	\[
	f(r_0 \comp h) \leq f(r_1 \comp h) \text{ for all } h : M \to R,
	\]
	we prove that $f$ uniquely factorizes through $[M, e] = e \comp (\blank)$.
	\[
	\begin{tikzcd}
		{[M, R]} \ar[r, shift left=1, "r_1 \comp (\blank)"] \ar[r, shift right=1, swap, "r_0 \comp (\blank)"] & {[M, A]} \ar[r, "e \comp (\blank)"] \ar[d, "f"] & {[M, B]} \ar[ld, dashed, "g"] \\
		& C & 
	\end{tikzcd}
	\]
	Define $g : [M, B] \to C$ by factorizing any given $t : M \to B$ as $t = e \comp t'$ (using~(2) of Proposition~\ref{prop:pure-char}) and putting
	\[
	g(t) = f(t').
	\]
	This mapping is not only independent of the choice of $t'$, it is even monotone.
	Indeed, for every $s \leq t$ in $[M, B]$ and every $s'$ with $s = e \comp s'$ we verify $f(s') \leq f(t')$.
	This follows from $r_0, r_1$ being the $\Pos$-kernel pair of $e$: we have $e \comp s' \leq e \comp t'$, thus there is $u \in [M, R]$ with $s' = r_0 \comp u$ and $t' = r_1 \comp u$, which implies $f(s') \leq f(t')$ as desired.
	Moreover, for each $t' \in [M, A]$ we have
	\[
	g(e \comp t') = f(t'),
	\]
	thus the desired triangle above commutes.
	Uniqueness is clear: if the triangle above commutes, we derive $g(t) = f(t')$ for all $t = e \comp t'$.
	
	\item[Sufficiency]
	Let $M$ be a finite space.
	Since $[M, e]$ is a $\Pos$-regular epimorphism, it is surjective: each $t \in [M, B]$ has the form $t = e \comp t'$ for some $t' \in [M, A]$.
	Thus, $e$ is a pure epimorphism (Proposition~\ref{prop:pure-char} (2)).
	
	\end{description}
	
	\end{proof}

	\begin{proposition}
	\label{prop:omg-mndic}
	Every \omegabasic variety $\Vvar$ is monadic over $\Pos$: the comparison functor $K : \Vvar \to \Pos^{\Tmon_\Vvar}$ is an enriched isomorphism.
	\end{proposition}
	
	\begin{proof}
	The category $\SigmaPos$ is complete (Remark~\ref{rem:forg-creat}) and $\Vvar$ is closed under weighted limits (Corollary~\ref{cor:omega-clos-w}), thus $\Vvar$ is complete.
	We apply Beck's theorem (\cite{dubuc}, Theorem~II.2.1) and prove that $U_\Vvar$ creates $U_\Vvar$-split coequalizers, thus $K$ is an isomorphism.
	
	Suppose that we are given homomorphisms $f_0, f_1 : A \to B$ in $\Vvar$ with a $U_\Vvar$-split coequalizers.
	That is, there are monotone maps $i$, $j$ and $e$ in $\Pos$ as follows
	\[
	\begin{tikzcd}
	U_\Sigma A \ar[r, shift left=1, "f_0"] \ar[r, shift right=1, swap, "f_1"] & U_\Sigma B \ar[r, swap, "c"] \ar[l, shiftarr={yshift=4ex}, swap, "i"] & C\phantom{X} \ar[l, bend right, swap, "j"]
	\end{tikzcd}
	\]
	satisfying
	\[
	c \comp j = \id, \; f_0 \comp i = \id \text{, and } f_1 \comp i = j \comp c.
	\]
	Assuming that $c$ is the coequalizer of $f_0$, $f_1$ in $\Pos$, we are to prove that $C$ carries a unique structure of an algebra in $\Vvar$ making $c$ a homomorphism.
	Moreover, this homomorphism is the coequalizer of $f_0$ and $f_1$ in $\Vvar$.
	
	Indeed, this is true in case $\Vvar = \SigmaPos$, the proof is completely analogous to that of Theorem~VI.8.1 in~\cite{maclane:cwm}.
	For $\Vvar$ in general we thus know that $C$ carries a unique structure of an algebra in $\SigmaPos$.
	But $c$, being split in $\Pos$, is a pure epimorphism, hence $B \in \Vvar$ implies $C \in \Vvar$.
	Since $c$ is a coequalizer of $f_0$, $f_1$ in $\SigmaPos$ and it lies in $\Vvar$, it is also a coequalizer in $\Vvar$.
	\end{proof}
	
	We next prove that for each \omegabasic variety $\Vvar$ the monad $\Tmon_\Vvar$ is finitary.
	For $\Vvar = \SigmaPos$ this is obvious: from the description of free algebras $F_\Sigma P$ in Remark~\ref{rem:free-alg} it clearly follows that $F_\Sigma : \Pos \to \SigmaPos$ preserves directed colimits.
	Thus, we just need to verify that $\Vvar$ is closed under directed colimits in $\SigmaPos$.
	Since we need a stronger statement later, we prove it now: every full subcategory of $\SigmaPos$ closed under products, subalgebras, and pure homomorphic images is closed under directed colimits.
	
	\begin{remark}
	\label{rem:dircol-props}
	\begin{enumerate}
		
		\item 
		Directed colimits in $\Pos$ are $\Set$-based.
		Indeed, let $D$ be a directed diagram of posets $D_i = (X_i, \leq)$ ($i \in I$) and connecting maps $d_{ij}$ ($i \leq j$ in $I$) in $\Pos$.
		Its colimit $c_i : D_i \to C$ ($i \in I$) in $\Pos$ is obtained as the quotient $C = (\coprod_{i \in I} D_i)/_\sim$ of the coproduct $\bigcup_{i \in I} X_i \times \{ i \}$ modulo the following equivalence
		\begin{center}
		$(x, i) \sim (x', i')$ iff $d_{ij}(x) = d_{i'j}(x')$ for some $j \in I$.
		\end{center}
		The equivalence classes $[x,i]$ are ordered as expected:
		\begin{center}
		$[x, i] \leq [x', i']$ iff $d_{ij}(x) \leq d_{i'j}(x')$ for some $j \in I$.
		\end{center}
		The colimit cocone is given by $c_i(x) = [x, i]$.
		
		\item 
		Directed colimits in $\SigmaPos$ are also $\Pos$-based:
		Given a diagram $D$ of algebras $D_i$ and connecting maps $d_{ij}$, for each $n$ we have $C^n = \colim D^n$ with colimit map $c_i^n$ in $\Pos$.
		Thus, given an $n$-ary symbol $\sigma$ there exists a unique monotone operation $\sigma_C : C^n \to C$ making the following square commutative
		\[
		\begin{tikzcd}
		{D_u^n} \ar[r, "\sigma_{D_i}"] \ar[d, swap, "c_i^n"] & {D_i} \ar[d, "c_i"] \\
		{C^n} \ar[r, swap, "\sigma_C"] & C
		\end{tikzcd}
		\qquad \text{($i \in I$)}
		\]
		It is easy to see that the resulting algebra on $C$ is the colimit of $D$ with the colimit homomorphisms $c_i : D_i \to C$ ($i \in I$).

	\end{enumerate}
	\end{remark}

	The proof of the following lemma is based on the proof of Theorem~3.9 in~\cite{adamek+rosicky}:
	
	\begin{lemma}
	\label{lem:clos-dircols}
	If a full subcategory $\K$ of $\SigmaPos$ is closed under products, subalgebras, and pure homomorphic images, then it is also closed under directed colimits.
	\end{lemma}
	
	\begin{proof}
	Let $D_i$ ($i \in I$) be a directed diagram as in Remark~\ref{rem:dircol-props} with $C = \colim_{i \in I} D_i$.
	If $D_i \in \K$ for all $i \in I$, we verify $C \in \K$.
	Without loss of generality assume
	\[
	D_i \neq \emptyset \text{ for every } i \in I.
	\]
	(In case all $D_i$ are empty, we have $C = \emptyset \in \K$. 
	Otherwise, we can delete from our diagram all empty algebras and take $C$ as a directed colimit of the subdiagram.)
	The algebra $A = \prod_{i \in I} D_i$ in $\K$ has the following subalgebra
	\[
	B \subseteq \prod_{i \in I} D_i.
	\]
	Its elements are the elements $x = (x_i)_{i \in I}$ in $\prod_{i \in I} D_i$ which some index $j \in I$ \emph{determines} in the sense that for all $i \geq j$ we have $x_i = d_{ji}(x_j)$.
	Every $j' \geq j$ then also determines $x$.
	Let us verify that $B$ is closed under operations in $A$.
	Let an $n$-ary operation $\sigma$ and an $n$-tuple $x^t$ ($t < n$) in $B$ be given.
	There exists $j \in I$ determining each $x^0, \dots, x^{n - 1}$.
	It follows that $j$ also determines $\sigma(x^t)_{t < k}$: indeed, the $i$-th component ($i \geq j$) is $\sigma_i(x_i^t)_{t < k}$.
	Since $x_i^t = d_{ji}(x_j^t)$ for each $t$, the fact that $d_{ij}$ is a homomorphism implies
	\begin{align*}
	\sigma_(x_j^t) & = \sigma_j(d_{ij}(x_i^t)) \\
	& = d_{ij}(\sigma_i(x_i^t))
	\end{align*}
	which is the unique image of the $i$-th component of $\sigma(x^t)_{t < l}$ under $d_{ij}$. Thus, $B \in \K$.
	
	We prove $C \in \K$ by finding a homomorphism $f : B \to C$ carried by a pure epimorphism.
	Given $x \in A$ determined by $i$, put
	\[
	f(x) = [x_i, i].
	\]
	This is independent of the choice of $i$ since $I$ is directed, and given $j \geq i$ we have $(x_i, i) \sim (x_j, j)$.
	Let us verify that $f$ satisfies~(3) in~Proposition~\ref{prop:pure-char}.
	
	Let $M$ be a finite subposet of $C$.
	For every comparable pair in $M$ there exists $i \in I$ and a pair $x \leq y$ in $D_i$ such that our pair is given by $[x, i] \leq [y, i]$.
	Since $M \times M$ is finite, we can choose the same $i$ for all comparable pairs in $M$.
	Then $c_i : D_i \to C$ restricts to an isomorphism between the subposet $\{ x \in D_i \mid [x, i] \in M \}$ and $M$, as required.
	\end{proof}
	
	\begin{corollary}
	\label{cor:TV-fin}
	For every \omegabasic variety $\Vvar$ the corresponding monad $\Tmon_\Vvar$ is finitary.
	\end{corollary}
	
	Indeed, $U_\Vvar : \Vvar \to \Pos$ is finitary because $\Vvar$ is closed under directed colimits, and $U_\Sigma: \SigmaPos \to \Pos$ is finitary by Remark~\ref{rem:dircol-props}~(2).
	Since $F_\Vvar$ is a left adjoint, $T_\Vvar = U_\Vvar \comp F_\Vvar$ is finitary.
	
	\begin{theorem}[Birkhoff's Theorem for Basic Varieties]
	\label{thm:omega-birk}
	A full subcategory of $\SigmaPos$ is a \omegabasic variety iff it is closed under products, subalgebras, and pure homomorphic images.
	\end{theorem}
	
	\begin{proof}
	Using Proposition~\ref{prop:omega-clos} we just need to prove that if $\K$ is a full subcategory closed under the three constructions above, then it is a basic variety.
	Let $\E$ be the set of all \omegabasic inequations that every algebra of $\K$ satisfies.
	The \omegabasic variety presented by $\E$ is denoted by $\Vvar$.
	We then have $\K \subseteq \Vvar$, and we prove $\K = \Vvar$.
	Both $\K$ and $\Vvar$ are monadic over $\Pos$: for $\Vvar$ see Proposition~\ref{prop:omg-mndic}.
	For $\K$ observe that in the proofs of Corollary~\ref{cor:omega-refl} and Proposition~\ref{prop:omg-mndic} we did not use any \omegabasic inequations, we only used the fact that the given variety is (as $\K$ is) closed under products, subalgebras, and pure homomorphic images.
	Let $T_\K = F_\K \comp U_\K$ be the monad given by the (right adjoint) forgetful functor $U_\K : \K \to \Pos$.
	We have monad units $\eta^\Vvar : \Id \to T_\Vvar$ and $\eta^\K : \Id \to T_\K$.
	
	Both $\K$ and $\Vvar$ are full reflective subcategories of $\SigmaPos$ with reflection maps carried by surjective homomorphisms.
	For every poset $P$ we thus have the reflections $e_\K: F_\Sigma P \to F_\K P$ and $e_\Vvar: F_\Sigma P \to F_\Vvar P$.
	Moreover, as $\K \subseteq \Vvar$, we know that $F_\K P$ lies in $\Vvar$, and we denote by $h : F_\Vvar P \to F_\K P$ the unique homomorphism with $h \comp \eta_P^\Vvar = \eta_P^\K$.
	We obtain a commutative triangle in $\SigmaPos$:
	\[
	\begin{tikzcd}
	& T_\Sigma P \ar[ld, swap, "e_\Vvar"] \ar[rd, "e_\K"] & \\
	F_\Vvar P \ar[rr, swap, "h"] & & F_\K P
	\end{tikzcd}
	\]
	We prove next that $h$ is invertible.
	Thus $\K$ contains the free algebras $F_\Vvar P$ of $\Vvar$ (for all posets $P$).
	Since both $\Vvar$ and $\K$ are monadic over $\Pos$, this proves $\K = \Vvar$.
	\begin{enumerate}

	\item 
	Let us first assume that $P$ is finite.
	Since $e_\K$ is surjective, so is $h$.
	Hence, our task is to prove for $x, y \in F_\Vvar P$ that
	\[
	h(x) \leq h(y) \text{ implies } x \leq y.
	\]
	Then $h$ is invertible in $\Pos$, and it is easy to verify that $h^{-1}$ is actually a homomorphism.
	(Given $a = \sigma_{F_\K P}(a_i)_{i < n}$ for $\sigma \in \Sigma_n$, then $h^{-1}(a) = \sigma_{F_\Vvar P}(h^{-1}(a_i))$ follows from $h$ being monic: we have $h(h^{-1}(a)) = a$ as well as $h(\sigma_{F_\Vvar P}(h^{-1}(a_i))) = \sigma_{F_\K P}(h \comp h^{-1} (a_i)) = a$.)
	
	To prove the above implication, choose terms $t, s \in T_\Sigma P$ with $\eps_\Vvar(t) = x$ and $\eps_\Vvar(s) = y$.
	Every algebra $A$ in $\K$ satisfies the \omegabasic inequation
	\[
	P \vdash t \leq s.
	\]
	Indeed, given a monotone map $f : P \to A$, the corresponding homomorphism $f^\sharp: T_\Sigma P \to A$ is the composite of $\eps_\K$ and the unique homomorphism $\ol{f} : F_\K P \to A$ with $f = \ol{f} \comp \eta_P^\K$.
	Thus, using the triangle above, we have
	\[
	f^\sharp = \ol{f} \comp h \comp \eps_\Vvar.
	\]
	We get the desired inequality $f^\sharp(t) = \ol{f} \comp h(x) \leq \ol{f} \comp h(y) = f^\sharp(s)$.
	Since $P \vdash t \leq s$ lies in $\E$, every algebra of $\Vvar$ satisfies it, in particular, $F_\Vvar P$ does.
	The interpretation $\eta_P: P \to F_\Vvar P$ yields $\eta_P^\sharp = e_\Vvar : T_\Sigma P \to F_\Vvar P$.
	Thus
	\[
	x = \eps_\Vvar(t) = \eta_P^\sharp(t) \leq \eta_P^\sharp(s) = \eps_\Vvar(s) = y,
	\]
	finishing item (1).
	
	\item 
	Let $P$ be an arbitrary poset.
	From Lemma~\ref{lem:clos-dircols} we know that $\Vvar$ is closed under directed colimits.
	Let us express $P = \colim_{i \in I} P_i$ as the directed colimit of all finite subposets.
	We know that $\K$ contains each algebra $F_\Vvar P_i$, hence, it also contains the algebra $F_\Vvar P = \colim_{i \in I} F_\Vvar P_i$.
	
	\end{enumerate}
	\end{proof}

	\section{\omegabasic Monads}
	\label{sec:omega-monads}
	
	We now characterize \omegabasic varieties $\Vvar$ as precisely the monadic categories over $\Pos$ for \emph{\omegabasic monads}.
	We already know that $\Vvar$ is isomorphic to a finitary monadic category.
	We still need an additional property (plus a proof of sufficiency):
	
	\begin{definition}
	\label{def:omega-mon}
	A \emph{\omegabasic monad} on $\Pos$ is an enriched finitary monad preserving epimorphisms.
	\end{definition}
	
	\begin{proposition}
	\label{prop:var-PosT}
	Every \omegabasic variety $\Vvar$ is isomorphic to $\Pos^\Tmon$ for some \omegabasic monad $\Tmon$.
	\end{proposition}
	
	\begin{proof}
	Using Proposition~\ref{prop:omg-mndic} and Corollary~\ref{cor:TV-fin}, we just need to verify that $T_\Vvar$ preserves epimorphisms.
	Equivalently: if $e : A \to B$ is a surjective morphism in $\Pos$, then the homomorphism $F_\Vvar e$ is also surjective.
	In $\SigmaPos$ we factorize $F_\Vvar e$ as a surjective homomorphism $c : F_\Vvar A \to C$ followed by a subalgebra embedding $m : C \to F_\Vvar B$.
	Then $c$ is a strong monomorphism in $\Pos$, and  we use the diagonal fill-in in $\Pos$:
	\[
	\begin{tikzcd}
	A \ar[r, "e"] \ar[d, swap, "\eta_A"] & B \ar[dd, "\eta_B"] \ar[ldd, swap, "d"] \\
	U_\Vvar F_\Vvar A \ar[d, swap, "c"] & \\
	U_\Vvar C \ar[r, swap, "m"] & U_\Vvar F_\Vvar B
	\end{tikzcd}
	\]
	Since $C$, as a subalgebra of $F_\Vvar B$, lies in $\Vvar$, and the universal map $\eta_B$ factorizes through the embedding of $C$ to $F_\Vvar B$, we conclude $C = F_\Vvar B$ and $m = \id$.
	Hence $F_\Vvar e = c$ is surjective.
	\end{proof}
	
	We next prove that for every \omegabasic monad $\Tmon$ the Eilenberg-Moore category is isomorphic to a \omegabasic variety.
	The following construction is analogous to that in~\cite{adv:ordered-algebras}.
	
	We assume that a fixed set $V = \{ x_i \}_{i \in \Nat}$ of pairwise disctinct variables is given, and denote by
	\[
	\ol{n} = \{ x_0, \dots, x_{n - 1} \}
	\]
	the discrete poset.
	Recall that $|P|$ denotes the underlying set of a poset~$P$ (Notation~\ref{not:pos-alg}).
	
	Recall that for every monad $\Tmon = (T, \mu, \eta)$ the Kleisli maps $k : X \to TY$ yield homomorphisms of the free algebras
	\[
	k^* = \mu_Y \comp Tk : TX \to TY.
	\]
	
	\begin{construction}
	\label{con:T-var}
	Let $\Tmon$ be a \omegabasic monad.
	We define a \omegabasic variety $\Vvar_\Tmon$ of $\Sigma$-algebras, where for every $n$ the $n$-ary symbols are the elements of $T\ol{n}$:
	\[
	\Sigma_n = |T\ol{n}| \text{ ($n \in \Nat$).}
	\]
	We impose three types of \omegabasic inequations, where $n$ and $m$ range over $\Nat$.
	Every symbol $\sigma \in \Sigma_n$ is considered to be the term $\sigma(x_0,\dots,x_{n - 1})$ in $T_\Sigma V$.
	\begin{description}
		
		\item[Type (1)] $P \vdash \sigma \leq \tau$, where $\sigma, \tau \in \Sigma_n$, and $P$ is a poset with $|P| = \ol{n}$ such that $Tj(\sigma) \leq Tj(\tau)$ for the identity-carried map $j : \ol{n} \to P$.
			
		\item[Type (2)] $\ol{m} \vdash k^*(\sigma) = \sigma(k(x_0), \dots, k(x_{n - 1}))$, where $\sigma\in \Sigma_n$ and $k : \ol{n} \to T\ol{m}$ is a mapping.
		
		\item[Type (3)] $\ol{n} \vdash \eta_{\ol{n}}(x_i) = x_i$ for all $i = 0, \dots, n - 1$.
		
	\end{description}
	\end{construction}
	
	\begin{proposition}
	\label{prop:foo}
	Let $(A,\alpha)$ be an algebra in $\Pos^\Tmon$ for a basic monad $\Tmon$.
	The following $\Sigma$-algebra $EA$ on the poset $A$ lies in $\Vvar_\Tmon$: we define the result of $\sigma_{EA} : A^n \to A$ for $\sigma \in T\ol{n}$ in an $n$-tuple $(a_i)_{i < n}$ representing a map $\ol{a} : \ol{n} \to A$ as follows:
	\[
	\sigma_{EA}(a_i)_{i < n} = \alpha \comp T\ol{a}(\sigma).
	\]
	\end{proposition}
	
	\begin{proof}
	We verify that $EA$ satisfies all \omegabasic inequations of the construction above.
	\begin{description}

	\item[Type (1)] 
	Let $f : P \to A$ be an interpretation.
	The $\Sigma$-homomorphism $f^\sharp : T_\Sigma P \to A$ fulfils for $\sigma$, representing the term $\sigma(x_i)_{i < n}$, that
	\[
	f^\sharp(\sigma) = \sigma_{EA}(f^\sharp(x_i)) = \sigma_{EA}(f \comp j(x_i)) = \alpha \comp T(f \comp j)(\sigma).
	\]
	Analogously $f^\sharp(\tau) = \alpha \comp T(f \comp j)(\tau)$.
	Since $Tj(\sigma) \leq Tj(\tau)$ and $\alpha \comp Tf$ is monotone, this proves the desired inequality $f^\sharp(\sigma) \leq f^\sharp(\tau)$.
	
	\item[Type (2)]
	First observe that $\sigma_{ET\ol{m}}$ (for the free algebra $(T\ol{m}, \mu_{\ol{m}})$) assigns to the $n$-tuple $k(x_i)$ the value
	\[
	\sigma_{ET\ol{m}}(k(x_i)) = \mu_{\ol{m}} \comp Tk(\sigma) = k^*(\sigma).
	\]
	Given an interpretation $f : \ol{m} \to A$, since $f^\sharp$ is a $\Sigma$-homomorphism, we get
	\[
	f^\sharp(k^*(\sigma)) = f^\sharp(\sigma_{ET\ol{m}}(k(x_i)) = \sigma_A(f^\sharp(k(x_i))).
	\]
	This is precisely $f^\sharp$ applied to the term $\sigma(k(x_0),\dots,k(x_{n - 1}))$.
	
	\item[Type (3)]
	Put $\sigma = \eta_{\ol{n}}(x_i)$.
	Then analogously to the preceding case $\sigma_{ET\ol{m}}$ is the $i$-th projection, and since $f^\sharp$ is a homomorphism, we get
	\[
	f^\sharp(\eta_{\ol{n}}(x_i)) = \sigma_{ET\ol{m}}(f^\sharp(x_0), \dots, f^\sharp(x_{n - 1}) = f^\sharp(x_i).
	\]
	
	\end{description}
	\end{proof}
	
	\begin{proposition}
	\label{prop:emb}
	Given algebras $(A, \alpha)$ and $(B, \beta)$ in $\Pos^\Tmon$ for a basic monad $\Tmon$, a monotone map $h : A \to B$ is a homomorphism in $\Pos^\Tmon$ iff it is a $\Sigma$-homomorphism $h : EA \to EB$.
	\end{proposition}
	
	\begin{proof}
	\begin{enumerate}[(a)]
	
		\item 
		Let $h$ be a homomorphism in $\Pos^\Tmon$:
		\[
		\begin{tikzcd}
		TA \ar[r, "\alpha"] \ar[d, swap, "Th"] & A \ar[d, "h"] \\
		TB \ar[r, swap, "\beta"] & B
		\end{tikzcd}
		\]
		Given $\sigma \in T\ol{n}$ and $f : n \to A$. we verify
		\[
		h \comp \sigma_A(f) = \sigma_B \comp h^n(f).
		\]
		The left-hand side is
		\[
		h \comp \alpha \comp Tf(\sigma) = \beta \comp T(h \comp f)(\sigma).
		\]
		The right-hand one yields the same result:
		\[
		\sigma_B(h \comp f) = \beta \comp T(h \comp f)(\sigma).
		\]
		
		\item
		Conversely, let $h$ be a $\Sigma$-homomorphism.
		We observe that the square above commutes when precomposed by $Tf$ for an arbitrary map $f : \ol{n} \to A$ ($n \in \Nat$):
		\[
		\beta \comp T(h \comp f) = h \comp \alpha \comp Tf : \Sigma_n \to A.
		\]
		Equivalently,
		\[
		\sigma_{EB}(h \comp f) = h \comp \sigma_{EA}(f),
		\]
		which is true since $h$ is a $\Sigma$-homomorphism.
		This is sufficient because the cocone of all $Tf$ is collectively epic.
		Indeed, since $T$ is finitary, the cocone of all $Tg$, where $g : M \to A$ is a monotone map and $M$ an arbitrary poset on $\ol{n}$ (for some $n \in \Nat$), is clearly collectively epic.
		For each $g$ let $j : \ol{n} \to M$ be the identity-carried morphism.
		Since $j$ is an epimorphism, so is $Tj$.
		Hence, the cocone of all $Tf$ for $f = g \comp j$ is collectively epic, too.
		
		For every $\sigma \in \Sigma_n$ it is our task to prove
		\[
		\beta \comp T(h \comp f)(\sigma) = h \comp \alpha \comp Tf(\sigma).
		\]
		
	\end{enumerate}
	\end{proof}
	
	\begin{corollary}
	\label{cor:conc-emb}
	We obtain a full embedding $E : \Pos^\Tmon \to \Vvar$ which is \emph{concrete}: the forgetful functors $U_{\Vvar_\Tmon}$ and $V_\Tmon : \Pos^\Tmon \to \Pos$ form a commutative triangle:
	\[
	\begin{tikzcd}
	{\Pos^\Tmon} \ar[rr, "E"] \ar[rd, swap, "V_\Tmon"] & & {\Vvar_\Tmon} \ar[ld, "U_{\Vvar_\Tmon}"] \\
	& {\Pos} & 
	\end{tikzcd}
	\]
	\end{corollary}
	
	\begin{theorem}
	\label{thm:mon-var}
	Every \omegabasic monad on $\Pos$ is the free-algebra monad of a \omegabasic variety.
	\end{theorem}
	
	\begin{proof}
	Given a \omegabasic monad $\Tmon = (T, \mu, \eta)$, we form its \omegabasic variety $\Vvar_\Tmon$ ( Construction~\ref{con:T-var}), and denote by $\wh{\Tmon} = (\wh{T}, \wh{\mu}, \wh{\eta})$ the free-algebra monad of $\Vvar_\Tmon$.
	We prove that there is a monad isomorphism $\Tmon \cong \wh{\Tmon}$, hence, $\Tmon$ is also the free-algebra monad of $\Vvar_\Tmon$.
	For that we verify that given a poset $M$, the $\Sigma$-algebra $E(TM, \mu_M)$ (corresponding to the free $\Tmon$-algebra on $M$) is the free algebra of $\Vvar_\Tmon$ on $M$ with the universal map $\eta_M$.
	From this it follows that the concrete full embedding $\wh{E} : \Pos^\Tmon \to \Pos^{\wh{\Tmon}}$ corresponding to $E$ in Corollary~\ref{cor:conc-emb} is an isomorphism, and this implies $\Tmon \cong \wh{\Tmon}$.
	
	Let $A$ be an algebra in $\Vvar_\Tmon$ and $f : M \to A$ be a monotone interpretation.
	We prove that there is a unique $\Sigma$-homomorphism $\wh{f} : E(TM) \to A$ with $f = \wh{f} \comp \eta_M$.
	\begin{enumerate}

	\item 
	First consider the discrete poset $M = \ol{n}$ ($n \in \Nat$).
	We define $\wh{f}$ in $\sigma \in |T \ol{n}| = \Sigma_n$ by
	\[
	\wh{f}(\sigma) = \sigma_A(f(x_0), \dots, f(x_{n - 1})).
	\]
	This map $\wh{f}$ is monotone, due to inequations of Type~(1) in Construction~\ref{con:T-var}: given $\sigma \leq \tau$ in $TM$, then $A$ satisfies $M \vdash \sigma \leq \tau$, thus $\sigma(f(x_i)) \leq \tau(f(x_i))$.
	Let us verify that $\wh{f}$ is a homomorphism: for all $r \in \Nat$ and $\tau \in \Sigma_r$ the square below commutes
	\[
	\begin{tikzcd}
	(T \ol{n})^r \ar[r, "\tau_{T\ol{n}}"] \ar[d, swap, "\wh{f}^r"] & T \ol{n} \ar[d, "\wh{f}"] \\
	A^r \ar[r, swap, "\tau_A"] & A
	\end{tikzcd}
	\]
	Indeed, by definition of $E(T \ol{n}, \mu_{\ol{m}})$, we have
	\[
	\tau_{T\ol{n}}(k) = \mu_{\ol{n}} \comp Tk(\tau) = k^*(\tau).
	\]
	Therefore for every $r$-tuple $k : r \to T \ol{n}$ the upper passage yields
	\[
	\wh{f} \comp \tau_{T\ol{n}}(k) = \wh{f}(k^*(\tau)) = (k^*(\tau))_A(f).
	\]
	Now $A$ satisfies Type~(2) inequations, thus,
	\[
	\wh{f} \comp \tau_{T\ol{n}}(k) = \tau_A(f \comp k(x_0), \dots, f \comp k(x_{r - 1}))
	\]
	which is the result of the lower passage, too:
	\[
	\tau_A \comp \wh{f}^r(k) = \tau_A(f \comp k).
	\]
	The $\Sigma$-homomorphism $\wh{f} : E(T \ol{n}) \to A$ fulfils $\wh{f} \comp \eta_{\ol{n}} = f$ due to equations of Type~(3).
	
	Uniqueness is obvious: since $\sigma$ represents $\sigma_{E(TM)}(x_0, \dots, x_{r - 1})$, from the fact that $\wh{f}$ is a homomorphism we get
	\[
	\wh{f}(\sigma) = \sigma_A(\wh{f}(x_0), \dots, \wh{f}(x_{n - 1})) = \sigma_A(f(x_0), \dots, f(x_{n - 1})).
	\]
	
	\item 
	Next consider an arbitrary finite poset $M$.
	Without loss of generality we can assume that its underlying set is $\ol{n}$ for some $n \in \Nat$.
	Let $j : \ol{n} \to M$ be the identity-carried map.
	
	Since $T$ preserves epimorphisms, $Tj$ is epic.
	We define $\wt{f} : TM \to A$ by
	\[
	\wt{f}(s) = \sigma_A(f \comp j) \text{ whenever } s = Tj(\sigma) \text{ for some } \sigma \in \Sigma_n.
	\]
	This is independent of the choice of $\sigma$, in fact, this defines a monotone map: given $t = Tj(\tau) \in TM$, we prove that
	\[
	s \leq t \text{ implies } \sigma_A(f \comp j) \leq \tau_A(f \comp j).
	\]
	We apply the Type~(1) inequation
	\[
	M \vdash \sigma \leq \tau.
	\]
	Since $A$ satisfies it, we get $f^\sharp(\sigma) \leq f^\sharp(\tau)$.
	Now $\sigma$ represents the term $\sigma(x_i)_{i < n}$, thus
	\[
	f^\sharp(\sigma) = \sigma_A(f^\sharp(x_i)) = \sigma_A(f \comp j(x_i)).
	\]
	Analogously for $\tau$.
	Thus $f^\sharp(\sigma) \leq f^\sharp(\tau)$, the desired inequality.
	
	Next we prove that $\wt{f}$ is a $\Sigma$-homomorphism.
	For every $r \in \Nat$ and $\sigma \in \Sigma_r$ consider the diagram below:
	\[
	\begin{tikzcd}
	(T \ol{n})^r \ar[rrr, "\sigma_{T \ol{n}}"] \ar[rd, "(Tj)^r"] \ar[dd, swap, "\wh{f}^r"] & & & T \ol{n} \ar[dd, "\wh{f}"] \ar[ld, swap, "Tj"] \\
	& (TM)^r \ar[r, "\sigma_{TM}"] \ar[ld, swap, "\wt{f}^r"] & TM \ar[rd, "\wt{f}"] & \\
	{A^r} \ar[rrr, swap, "\sigma_A"] & & & A
	\end{tikzcd}
	\]
	The square commutes by Item~(1), and the upper part does since $Tj$ is a $\Sigma$-homomorphism (Proposition~\ref{prop:emb}).
	Thus, the lower part commutes when precomposed by $(Tj)^r$.
	Since $Tj$ is epic, so is $(Tj)^r$.
	Hence, the lower part commutes, proving that $\wt{f}$ is a $\Sigma$-homomorphism.
	It is unique because $\wh{f}$ is unique, and $Tj$ is epic.
	
	\item 
	Finally, let $M$ be an arbitrary poset.
	By Corollary~\ref{cor:TV-fin} both monads $\Tmon$ and $\wh{\Tmon}$ are finitary.
	Since they agree on finite posets, they also agree on $\Pos$.

	\end{enumerate}
	\end{proof}
	
	\begin{corollary}
	\label{cor:vars-mons}
	Basic varieties of ordered algebras are, up to isomorphism, precisely the categories $\Pos^\Tmon$ for \omegabasic monads $\Tmon$.
	\end{corollary}

	\section{Congruences and $\Pos$-congruences}
	\label{sec:congruences}
	
	For classical varieties $\Vvar$ of (non-ordered) algebras a typical property is the effectivity of congruences.
	Indeed, Lawvere~\cite{lawvere:thesis} characterized varieties, up to equivalence, as categories with effective congruences and a varietal generator~(Definition~\ref{def:var-gen}).
	In the rest  of our paper we present an analogous characterization of \omegabasic varieties.
	But we first shortly recall Lawvere's result, and the corresponding result of~\cite{adamek:cats-vars-class-or-ord-algs} characterizing varieties of ordered algebras.
	
	\subsection{Ordinary categories}

	\begin{notation}
	Throughout this subsection $\K$ denotes an arbitrary category.
	\end{notation}
	
	Recall that a \emph{relation} on an object $A$ of $\K$ is a collectively monic pair $r_0, r_1 : R \to A$ of morphisms.
	(If $A \times A$ exists, then $\langle r_0, r_1 \rangle : R \to A \times A$ represents a subobject.)
	For every object $S$ the hom-functor $\K(S,\blank)$ takes the relation to the set-theoretic relation on $\K(S,A)$ consisting of all pairs $(r_0 \comp s, r_1 \comp s)$ for morphisms $s : S \to R$.
	
	\begin{definition}
	\label{def:cong}
	A \emph{congruence} on an object $A$ is a relation which every hom-functor $\K(S,\blank)$ takes to an equivalence relation:
	\begin{enumerate}[(a)]

	\item Reflexivity: for every morphism $s : S \to R$ the pair $(s, s)$ factorizes through $(r_0, r_1)$.
	
	\item Symmetry: for every morphism $s : S \to R$ there exists $s' : S \to R$ with $r_0 \comp s = r_1 \comp s'$ and $r_1 \comp s' = r_0 \comp s$.
	
	\item Transitivity: given morphisms $s, s', s'' : S \to R$ such that both $(s, s')$ and $(s', s'')$ factorize through $(r_0, r_1)$, then $(s, s'')$ also factorizes through it.
	
	\end{enumerate}
	\end{definition}
	
	\begin{remark}
	\begin{enumerate}

	\item
	Lawvere worked, for a given object $G$, with the concept of a \emph{$G$-congruence}: a relation that just the hom-functor $\K(G,\blank)$ takes to an equivalence relation.
	
	\item
	Condition (a) simplifies: by choosing $s = \id_R$, it just states that there exist $d : R \to R$ splitting $r_0$ and $r_1$: $r_i \comp d = \id_R$.
	Analogously, condition (b) simplifies: it just states that $(r_1, r_0)$ factorizes through $(r_0, r_1)$.
	
	If $\K$ has pullbacks, then condition (c) also simplifies: forming the pullback of $r_1$ and $r_0$ below
	\[
	\begin{tikzcd}[column sep=tiny, row sep=small]
		& & P
		\ar[ld, swap, "p_0"]
		\ar[rd, "p_1"]
		\ar[dd, phantom, ""{pullback, rotate=-45}, very near start] & & \\
		& R
		\ar[ld, swap, "r_0"]
		\ar[rd, swap, "r_1"]
		& & R
		\ar[ld, "r_0"]
		\ar[rd, "r_1"]
		& \\
		A & & A & & A
	\end{tikzcd}
	\]
	the pair $(r_0 \comp p_0, r_1 \comp p_1)$ factorizes through $(r_0, r_1)$.
	
	\end{enumerate}
	\end{remark}

	A typical congruence on $A$ is the kernel pair of a morphism with domain $A$.
	A category has \emph{effective congruences} if, conversely, every congruence is a kernel pair of some morphism.
	Lawvere worked with \emph{effective $G$-congruences}: every $G$-congruence is a kernel pair of some morphism.

	\begin{lemma}[\cite{adamek:cats-vars-class-or-ord-algs}, Proposition~2.12]
	Let $G$ be a regular generator of $\K$ such that $\K$ has effective $G$-congruences.
	Then $\K$ has effective congruences.
	\end{lemma}
	
	Lawvere also introduced the following concept.

	\begin{notation}
	The copower of an object $G$ by a set $M$ is denoted by $M \copower G$.
	\end{notation}
	
	\begin{definition}
	\label{def:abs-fin}
	An object $G$ is \emph{abstractly finite} if it has all copowers $M \copower G$ ($M$ a set), and every morphism from $G$ to $M \copower G$ factorizes through a finite subcopower $m \copower G : M_0 \copower G \hookrightarrow M \copower G$ ($m : M_0 \hookrightarrow M$ a finite subset).
	\end{definition}
	
	It is easy to see that every finitely generated object is abstractly finite.
	But not conversely:
	
	\begin{examples}
	\begin{enumerate}

	\item In $\Set$ abstractly finite sets are precisely the finite ones.
	
	\item In $\Pos$ every finite poset is abstractly finite, but not vice versa.
	Abstract finiteness means that the poset has finitely many connected components.
	
	\item In the category of metric spaces and nonexpanding maps (where no nonempty space is a finitely presentable object) every finite space is abstractly finite.

	\end{enumerate}
	\end{examples}
	
	\begin{definition}
	An object $G$ with copowers is a \emph{regular projective} if $\K(G,\blank)$ preserves regular epimorphisms.
	That is, given a regular epimorphism $e : X \to Y$, every morphism from $G$ to $Y$ factorizes through it:
	\[
	\begin{tikzcd}
	& G \ar[ld, swap, dashed, "\exists"] \ar[rd, "\forall"] & \\
	X \ar[rr, swap, "e"] & & Y
	\end{tikzcd}
	\]
	\end{definition}
	
	\begin{example}
	Every \emph{classical variety} $\Vvar$ (of non-ordered $\Sigma$-algebras presented by equations) has free algebras $F_\Vvar X$, $X \in \Set$: the forgetful functor of $\Vvar$ has a left adjoint $F_\Vvar$.
	The algebra $G = F_\Vvar \One$ is an abstractly finite, regularly projective strong generator.
	In fact, a regular generator (this is, for regular projectives, an equivalent condition).
	\end{example}
	
	\begin{definition}[\cite{adamek:cats-vars-class-or-ord-algs}]
	\label{def:var-gen}
	A \emph{varietal generator} is an abstractly finite, regularly projective strong generator.
	\end{definition}
	
	The following theorem from~\cite{adamek:cats-vars-class-or-ord-algs} slightly improves Lawvere's characterization of varieties~\cite{lawvere:thesis}, Theorem~3.2.1.
	We use effective $G$-congruences (however, this is equivalent to effective congruences).

	\begin{theorem}[\cite{adamek:cats-vars-class-or-ord-algs}, Theorem~2.19]
	\label{thm:clasvars}
	Classical varieties are, up to isomorphism, precisely the categories which have
	\begin{enumerate}

	\item Kernel pairs and their coequalizers.
	
	\item A varietal generator $G$.
	
	\item Effective $G$-congruences.
	
	\end{enumerate}
	\end{theorem}
	
	\subsection{$\Pos$-enriched categories}
	
	\begin{notation}
	In the present subsection a $\Pos$-enriched category $\K$ is assumed to be given.
	\end{notation}
	
	Analogously to Theorem~\ref{thm:clasvars}, in the characterization of varieties of ordered algebras (presented by inequations $t \leq s$) the role of coequalizers is played by coinserters.
	And the role of regular epimorphisms is played by $\Pos$-regular ones:
	
	\begin{definition}
	\label{def:order-notions}
	\begin{enumerate}

	\item
	An \emph{embedding} is a morphism $e : A \to B$ such that
	\[
	e \comp s_0 \leq e \comp s_1 \text{ implies } s_0 \leq s_1
	\]
	for all pairs $s_0, s_1 : S \to A$.
	Dually, a \emph{quotient} is a morphism $e : A \to B$ such that
	\[
	s_0 \comp e \leq s_1 \comp e \text{ implies } s_0 \leq s_1
	\]
	for all pairs $s_0, s_1 : B \to S$.
	
	\item A pair $r_0, r_1 : R \to A$ is a \emph{relation} if it is a \emph{collective embedding}:
	\[
	r_i \comp s_0 \leq r_i \comp s_1 \text{ ($i = 0, 1$) implies } s_0 \leq s_1
	\]
	for all pairs $s_0, s_1 : S \to R$.

	\item The \emph{coinserter} of a parallel pair $s_0, s_1 : S \to A$ is the universal morphism $e : A \to B$ with respect to $e \comp s_0 \leq e \comp s_1$.
	That is, $e$ is a quotient such that every morphism $f : A \to C$ with $f \comp s_0 \leq f \comp s_1$ factorizes through $e$.
	
	\item A \emph{$\Pos$-regular epimorphism} is a morphism which is the coinserter of some reflexive parallel pair.
	
	\end{enumerate}
	\end{definition}
	
	\begin{example}
	\label{ex:subregs-surj}
	In every \omegabasic variety $\Vvar$ the $\Pos$-regular epimorphisms are precisely the surjective homomorphisms.
	Indeed, this holds in $\SigmaPos$ (\cite{adamek+rosicky:vars-ord-algs}, Proposition~4.4).
	Since $\Vvar$ is closed under subobjects, every coinserter in $\Vvar$ is surjective.
	Conversely, every surjective homomorphism $e : A \to C$ in $\Vvar$ is the coinserter of its $\Pos$-kernel pair $r_0, r_1 : R \to A$ in $\SigmaPos$.
	Since $R$ is a subobject of $A \times A$ and $\Vvar$ is closed under products and subobjects, we see that $R \in \Vvar$.
	It follows that $c$ is a coinserter of $r_0, r_1$ in $\Vvar$. 
	\end{example}
	
	\begin{remark}
	\begin{enumerate}

	\item 
	In the definition of coinserter, the order in which $s_0$ and $s_1$ are considered is important: we should speak about an ordered pair.
	We indicate this by choosing the indices $0$ and $1$.
	(This does not mean that we require $s_0 \leq s_1$.)
	
	\item 
	In classical varieties $\Vvar$ coequalizers of reflexive parallel pair are special: they are preserved by the forgetful functor to $\Set$.
	Analogously, coinserters of reflexive parallel pairs in varieties $\Vvar$ of ordered algebras are preserved by the forgetful functor to $\Pos$.
	This is the reason for using reflexive pairs in item~(4) of Definition~\ref{def:order-notions}.
	
	\item 
	Every $\Pos$-kernel pair $r_0, r_1 : R \to A$ of a morphism $e : A \to B$ is easily seen to be a transitive relation.
	It is also reflexive, in fact, it has the following stronger property:

	\end{enumerate}
	\end{remark}
	
	\begin{definition}[\cite{AS}]
	A relation $r_0, r_1 : R \to A$ in an order-enriched category is \emph{order-reflexive} if every comparable parallel pair $s_0 \leq s_1 : S \to A$ factorizes through it.
	
	A \emph{$\Pos$-congruence}\footnote{Aravantinos-Sotilopoulos used the name congruence.} is an order-reflexive and transitive relation.
	\end{definition}
	
	\begin{example}[\cite{adamek:cats-vars-class-or-ord-algs}]
	\begin{enumerate}

	\item 
	In $\Pos$, a $\Pos$-congruence on a poset $A$ is a preorder on $|A|$ containing the order-relation of $A$.
	
	\item In $\SigmaPos$ a $\Pos$-congruence on an algebra $A$ is a preorder on $|A|$ compatible with the operations and containing the order of $A$.
	
	\end{enumerate}
	\end{example}
	
	Every $\Pos$-kernel pair of a morphism $f : A \to B$ is a $\Pos$-congruence on $A$.
	
	\begin{definition}
	A category has \emph{effective $\Pos$-congruences} if every $\Pos$-congruence is the $\Pos$-kernel pair of some morphism.
	\end{definition}
	
	\begin{proposition}
	\label{prop:vars-eff-subc}
	The forgetful functor of $\SigmaPos$ creates coinserters of $\Pos$-congruences.
	Thus, all varieties of ordered algebras have effective $\Pos$-congruences.
	\end{proposition}
	
	See~\cite{adamek:cats-vars-class-or-ord-algs}, Corollary~5.4 and the proof of Proposition~4.17.
	
	\begin{example}
	In contrast, \omegabasic varieties do not have effective $\Pos$-congruences, in general.
	Consider $\Set$ as a \omegabasic variety (Example~\ref{ex:vars}~(3)).
	In $\Pos$ we have, for $R$ and $A$ discrete, the following coinserter yielding a $2$-chain $C$
	\[\tikz[
	overlay]{
		\draw (0.1,0.2) rectangle (0.6,0.7);
		\draw (2.3,-0.5) rectangle (2.9,1.3);
		\draw (4.5,-0.5) rectangle (5.1,1.3);
	}
	\begin{tikzcd}[row sep=tiny]
	& \bullet & \bullet \ar[dd, no head] \\
	\bullet \ar[ur, bend left, mapsto, shorten <= 0.5em, shorten >= 0.5em, "r_1"]
	\ar[dr, bend right, mapsto, swap, shorten <= 0.5em, shorten >= 0.5em, "r_0"]  & \phantom{\bullet} \ar[r, shorten <= 0.5em, shorten >= 0.5em, "c"] & \phantom{\bullet} \\
	& \bullet & \bullet \\
	R & A & C
	\end{tikzcd}
	\]
	The relation $r_0, r_1 : R \to A$ is a $\Pos$-congruence in $\Set$ which is not a $\Pos$-kernel pair.
	\end{example}
	
	\begin{remark}
	\begin{enumerate}

	\item An object $G$ is a \emph{$\Pos$-regular projective} if its hom-functor preserves $\Pos$-regular epimorphisms: given a $\Pos$-regular epimorphism $e: X \to Y$, every morphism from $G$ to $Y$ factorizes through $e$.
	
	Example: in $\Pos$ itself, $\Pos$-regular projectives are precisely the discrete posets.
	The sufficiency follows from $\Pos$-regular epimorphisms being surjective.
	For the necessity use the $\Pos$-regular epimorphism $e : |G| \to G$ carried by the identity map.
	
	\item An object $G$ is a \emph{strong generator} if its hom-functor is conservative.
	Equivalently: given a parallel pair $f_0, f_1 : X \to Y$ such that $f_0 \comp g \leq f_1 \comp g$ holds for all $g : G \to X$, then $f_0 \leq f_1$.
	
	In $\Pos$ all nonempty posets have this property.

	\end{enumerate}
	\end{remark}
	
	Recall abstract finiteness (Definition~\ref{def:abs-fin}).
	
	\begin{definition}[\cite{adamek:cats-vars-class-or-ord-algs}]
		A \emph{$\Pos$-varietal generator} is an abstractly finite, $\Pos$-regularly projective strong generator.
	\end{definition}

	Example: In every variety $\Vvar$ of ordered algebras the free algebra $F_\Vvar \One$ is a $\Pos$-varietal generator.
	
	\begin{theorem}[\cite{adamek:cats-vars-class-or-ord-algs}, Theorem~5.8]
	An order-enriched category is equivalent to a variety of ordered algebras iff it has
	\begin{enumerate}

	\item 
	$\Pos$-kernel pairs and reflexive coinserters.
	
	\item 
	A $\Pos$-varietal generator.
	
	\item 
	Effective $\Pos$-congruences.
	
	\end{enumerate}
	\end{theorem}
	
	Since our goal is to provide an analogous characterization of \omegabasic varieties (which, however, do not have effective $\Pos$-congruences), we need to weaken the concept of effectivity.
	We apply Lawvere's idea, and work in~(2) with $\Pos$-$G$-congruences for generator $G$, a concept we introduce next.
	Recall pure epimorphisms in $\Pos$ from~Propositions~\ref{prop:pure-char} and~\ref{prop:pure-homs}.
	
	\begin{definition}
	Let $G$ be an object of an order-enriched category $\K$.
	A \emph{$\Pos$-$G$-regular epimorphism} is a $\Pos$-regular epimorphism which the hom-functor $\K(G,\blank)$ takes to a pure epimorphism in $\Pos$.
	\end{definition}
	
	\begin{examples}
	\begin{enumerate}

	\item 
	Choose $G = \One$ in $\K = \Pos$.
	Then
	\[
	\Pos\text{-}G\text{-regular} = \text{pure}.
	\]
	\item 
	In a \omegabasic variety $\Vvar$ with $G = F_\Vvar \One$ we obtain precisely the homomorphisms carried by pure epimorphisms in $\Pos$.
	
	\end{enumerate}
	\end{examples}
	
	\begin{definition}
	A \emph{$\Pos$-$G$-congruence} is a $\Pos$-congruence whose coinserter is preserved by the hom-functor of $G$.
	
	An order-enriched category has \emph{effective $\Pos$-$G$-congruences} if every $\Pos$-$G$-congruence is the $\Pos$-kernel pair of some morphism.
	\end{definition}
	
	\begin{proposition}
	Let $G = F_\Vvar \One$ in a \omegabasic variety $\Vvar$.
	Then $\Vvar$ is closed under coinserters of $\Pos$-$G$-congruences in $\SigmaPos$.
	\end{proposition}
	
	\begin{proof}
	\begin{enumerate}

	\item 
	Every $\Pos$-congruence $r_0, r_1 : R \to A$ in $\Vvar$ is also a $\Pos$-congruence in $\SigmaPos$.
	Indeed, transitivity is clear since $\Vvar$ is closed under pullbacks (Proposition~\ref{prop:omega-clos}).
	To verify order-reflexivity, use Corollary~\ref{cor:omega-refl}: for every pair $s_0 \leq s_1 : S \to A$ in $\SigmaPos$ we have a surjective reflection $\rho : S \to \ol{S}$ of $S$ in $\Vvar$.
	Consider the unique morphisms $\ol{s}_i : \ol{S} \to A$ with $s_i = \ol{s}_i \comp \rho$ ($i = 0,1$):
	\[
	\begin{tikzcd}
	\ol{S} \ar[rd, shift left=1, "\ol{s}_1"] \ar[rd, shift right=1, swap, "\ol{s}_0"] \ar[d, dashed, swap, "t"] & S \ar[l, swap, "\rho"] \ar[d, shift left=1, "s_1"] \ar[d, shift right=1, swap, "s_0"] \\
	R \ar[r, shift left=1, "r_1"] \ar[r, shift right=1, swap, "r_0"] & A
	\end{tikzcd}
	\]
	They fulfil $\ol{s}_0 \leq \ol{s}_1$ because $\rho$ is surjective.
	Therefore, there exists a factorization $t : \ol{S} \to R$ with $\ol{s}_i = r_i \comp t$.
	The morphism $t \comp \rho$ then fulfils $s_i = r_i \comp (t \comp \rho)$ for $i = 0, 1$.

	\item 
	Let $r_0$, $r_1$ be a $\Pos$-$G$-congruence in $\Vvar$ with the coinserter $c: A \to C$ (in $\Vvar$).
	Since $U_\Vvar \cong \K(G,\blank)$, this coinserter is preserved by $U_\Vvar$.
	The forgetful functor $U_\Sigma : \SigmaPos \to \Pos$ creates coinserters due to $\K(G, \blank) \cong U_\Vvar$.
	For the full embedding $E : \Vvar \to \SigmaPos$ we have the commutative triangle below
	\[
	\begin{tikzcd}
	\Vvar \ar[rr, "E"] \ar[rd, swap, "U_\Vvar"] & & \SigmaPos \ar[ld, "U_\Sigma"] \\
	& \Pos &
	\end{tikzcd}
	\]
	Since $U_\Sigma$ creates coinserters of $\Pos$-congruences (Proposition~\ref{prop:vars-eff-subc}) and $U_\Vvar$ preserves the coinserter of $r_0$, $r_1$, it follows from~(1) that $E$ also preserves that coinserter.

	\end{enumerate}
	\end{proof}
	
	\begin{corollary}
	\label{cor:vars-eff-subc}
	Every \omegabasic variety $\Vvar$ has, for $G = F_\Vvar \One$, effective $\Pos$-$G$-congruences.
	\end{corollary}
	
	\begin{proof}
	Let $r_0, r_1 : R \to K$ be a $\Pos$-$G$-congruence in $\Vvar$ with coinserter $k : K \to L$.
	We prove that $r_0$, $r_1$ is the $\Pos$-kernel pair of $k$.
	\begin{enumerate}
		
	\item 
	The pair $r_0$, $r_1$ is a $\Pos$-congruence in $\SigmaPos$ (see Item~(1) of the preceding proof).
	Since $\K(G, \blank) \cong U_\Vvar$, the map $k$ is a coinserter of $r_0$, $r_1$ in $\Pos$, and
	thus also in $\SigmaPos$ (Proposition~\ref{prop:vars-eff-subc}).
	
	\item 
	As $\SigmaPos$ has effective $\Pos$-congruences (Proposition~\ref{prop:vars-eff-subc}), there is a homomorphism $k' : K \to L'$ with $\Pos$-kernel pair $r_0$, $r_1$.
	Due to the factorizations (surjective morphism, embedding) in $\SigmaPos$, we can assume that $k'$ is surjective, thus a $\Pos$-regular epimorphism (Example~\ref{ex:subregs-surj}).
	Choose $r_0', r_1' : R' \to K$ with coinserter $k'$:
	\[
	\begin{tikzcd}
	& R' \ar[d, shift left=1, "r_1'"] \ar[d, shift right=1, swap, "r_0'"] \ar[ld, dashed, swap, "u"] & \\
	R \ar[r, shift left=1, "r_1"] \ar[r, shift right=1, swap, "r_0"] & K \ar[r, "k"] \ar[d, "k'"] & L \ar[ld, dashed, "v"] \\
	& L' &  
	\end{tikzcd}
	\]
	Since $k' \comp r_0 \leq k' \comp r_1$, there is a factorization $v$ of $k'$ through the coinserter $k$.
	From $k' \comp r_0' \leq k' \comp r_1'$ we get a factorization $u$ of $r_0'$, $r_1'$ through the $\Pos$-kernel pair $r_0$, $r_1$ of $k'$.
	This proves that $v$ is an isomorphism: the inverse morphism is the factorization of $k$ through $k'$ (the coinserter of $r_0'$, $r_1'$) which we obtain due to
	\[
	k \comp r_0' = k \comp r_0 \comp u \leq k \comp r_1 \comp u = k \comp r_1'.
	\]
	Thus $r_0$, $r_1$ is the $\Pos$-kernel pair of $k$ in $\SigmaPos$.
	
	\item 
	Since $\Vvar$ is closed in $\SigmaPos$ under $\Pos$-kernel pairs (Example~\ref{ex:subker}), this proves that $r_0$, $r_1$ is the $\Pos$-kernel pair of $k$ in $\Vvar$.
	
	\end{enumerate}
	\end{proof}
	
	\begin{proposition}
	\label{prop:subvar-gen}
	In a \omegabasic variety $\Vvar$ the object $G = F_\Vvar \One$ is a $\Pos$-varietal generator.
	\end{proposition}
	
	\begin{proof}
	For every set $M$, we have
	\[
	F_\Vvar M = M \copower G
	\]
	because
	the left adjoint $F_\Vvar$ preserves coproducts, and $M = M \copower \One$ in $\Set$.
	Let $G$ be the free algebra of $\Vvar$ on $\{ x \}$ for $x \in |G|$.
	\begin{enumerate}

	\item 
	$G$ is abstractly finite.
	Indeed, $\Vvar$ is reflective in $\SigmaPos$ and all reflection maps $\rho_A : A \to \ol{A}$ of $\Sigma$-algebras in $\Vvar$ are surjective (Corollary~\ref{cor:omega-cot}).
	Let $f : G \to M \copower G$ be a morphism of $\Vvar$, it is determined by $f(x)$.
	Since $\rho_M$ is surjective, we have a term $t \in T_\Sigma M$ with
	\[
	f(x) = \rho_M(t).
	\]
	The term $t$ contains only finitely many variables, thus, there is a finite subset $m : M_0 \hookrightarrow M$ with $t \in F_\Sigma M_0$.
	The commutative square below
	\[
	\begin{tikzcd}
	T_\Sigma M_0 \ar[r, "T_\Sigma m"] \ar[d, swap, "\rho_{M_0}"] & T_\Sigma M \ar[d, "\rho_M"] \\
	F_\Vvar M_0 \ar[r, swap, "F_\Vvar m"] & F_\Vvar M
	\end{tikzcd}
	\]
	yields $f(x) = F_\Vvar m(\rho_{M_0}(t))$.
	Therefore $f$ factorizes through $F_\Vvar m$.
	
	\item 
	$G$ is $\Pos$-regularly projective.
	Indeed, every $\Pos$-regular epimorphism $c$ in $\Vvar$:
	\[
	\begin{tikzcd}
	R \ar[r, shift left=1, "r_1"] \ar[r, shift right=1, swap, "r_0"] & A \ar[r, "c"] & C
	\end{tikzcd}
	\]
	is surjective.
	This follows from the fact that the subalgebra $c[A]$ of $C$ lies in $\Vvar$ (which is closed under subalgebras by Proposition~\ref{prop:omega-clos}), thus the universal property of $c$ implies $c[A] = C$.
	
	For every morphism $f : G \to C$ there is $a \in |A|$ with $c(a) = f(x)$.
	The unique morphism $g : G \to A$ with $g(x) = a$ fulfils $c \comp g(x) = f(x)$, which implies $c \comp g = f$.

	\item 
	$G$ is a strong generator: for every object $X$ the canonical morphism $c_X: \coprod_{g : G \to X} G \to X$ is surjective.
	In fact, $\coprod_{g : G \to X} G$ is the free algebra on $|\K(G,X)|$, and for every element of $|X|$ we have the corresponding morphism $g : F_\Vvar \One \to X$.
	Therefore, given $f_0, f_1 : X \to Y$ with $f_0 \comp g \leq f_1 \comp g$ for all $g : G \to X$, it follows that $f_0 \leq f_1$.
		
	\end{enumerate}
	\end{proof}
	
	\begin{theorem}
	\label{thm:main}
	An order-enriched category is equivalent to a \omegabasic variety iff it has
	\begin{enumerate}
	
	\item 
	Reflexive coinserters and $\Pos$-kernel pairs.
	
	\item 
	A $\Pos$-varietal generator $G$.
	
	\item 
	Effective $\Pos$-$G$-congruences.
	
	\end{enumerate}
	\end{theorem}
	
	\begin{proof}
	Necessity is clear: given a \omegabasic variety $\Vvar$, the object $G = F_\Vvar \One$ is a $\Pos$-varietal generator (Proposition~\ref{prop:subvar-gen}) and $\Pos$-$G$-congruences are effective (Corollary~\ref{cor:vars-eff-subc}).
	The category $\SigmaPos$ has reflexive coinserters and $\Pos$-kernel pairs.
	Since $\Vvar$ is a full reflexive subcategory (Corollary~\ref{cor:omega-refl}), it also has reflexive coinserters and $\Pos$-kernel pairs.
	
	For the sufficiency, let $\K$ be a category satisfying (1)-(3).
	Then $\K$ has weighted limits and colimits (\cite{adamek:cats-vars-class-or-ord-algs}, Proposition~4.22).
	Let $\Sigma$ be the signature whose $n$-ary operation symbols are the morphisms from $G$ to $n \copower G$:
	\[
	\Sigma_n = |\K(G, n \copower G)| \quad \text{ for } n \in \Nat.
	\]
	Every object $K$ of $\K$ yields an ordered algebra $EK$ on the poset $\K(G, K)$.
	Its operation $\sigma_{EK}$ (for $\sigma : G \to n \copower G$) assigns to an $n$-tuple $f_i : G \to K$ ($i < n$) the following composite
	\[
	\sigma_{EK}(f_0, \dots, f_{n - 1}) \equiv G \xrightarrow{\sigma} n \copower G \xrightarrow{[f_i]} G.
	\]
	This yields a functor
	\[
	E : \K \to \SigmaPos
	\]
	defined on morphisms $h : K \to K'$ by $Eh = \K(G,h)$.
	\begin{enumerate}[(a)]
	
	\item 
	The functor $E$ is fully faithful and preserves limits and directed colimits.
	This is proved completely analogously to items (2a) and (2b) of the proof of Theorem~4.8 in~\cite{adamek+rosicky:vars-ord-algs}.
	
	\item 
	Let $\ol{E} : \K \to \ol{\K}$ denote the codomain restriction of $E$, where $\ol{\K}$ is the closure of $E(\K)$ under isomorphism.
	Then $\ol{E}$ is an equivalence functor.
	We prove that $\ol{\K} \subseteq \SigmaPos$ is a \omegabasic variety, thus finishing the proof of the theorem.
	We apply Theorem~\ref{thm:omega-birk}:
	\begin{description}
	
	\item[(b1)]
	$\ol{\K}$ is closed under products because $\K$ has products and $\ol{E}$ preserves them by Item~(a).
	
	\item[(b2)]
	$\ol{K}$ is closed under subalgebras.
	Indeed, we first observe that every morphism $f : A \to B$ of $\K$ factorizes as a $\Pos$-regular epimorphism followed by an embedding.
	For that we form its $\Pos$-kernel pair $r_0, r_1 : R \to A$ and the coinserter $c : A \to C$ of $r_0$, $r_1$.
	We obtain a morphism $m : C \to B$ with $f = m \comp c$, and our task is to prove that it is an embedding:
	\[
	m \comp u_0 \leq m \comp u_1 \text{ implies } u _0 \leq u_1.
	\]
	Since $G$ is a strong generator, we can restrict ourselves to pairs $u_0$, $u_1$ with domain $G$.
	Now $G$ is a $\Pos$-regular projective, thus there are factorizations $v_i : G \to A$ with $u_i = c \comp v_i$ ($i = 0, 1$).
	Since $m$ is an embedding, we conclude that $f \comp v_0 \leq f \comp v_1$ (from $f \comp v_i = m \comp c \comp v_i$), whence there exists $v : G \to R$ with $v_i = r_i \comp v$.
	This yields $u_0 \leq u_1$ due to $u_i = c \comp r_i \comp v$.
	
	Using the above factorizations, the proof that $\ol{K}$ is closed under subalgebras is precisely as~\cite{adamek:cats-vars-class-or-ord-algs}, Theorem~5.8 (see Item c(ii) of the proof).
	
	\item[(b3)]
	$\ol{K}$ is closed under pure homomorphic images.
	Let $e : EK \to A$ be a homomorphism carried by a pure epimorphism.
	Our task is to verify that $A$ lies in $\ol{\K}$.
	Since $\ol{\K}$ is closed under products and subalgebras, the $\Pos$-kernel pair of $e$ lies in $\ol{\K}$.
	Now $E$ gives an equivalence $\K \simeq \ol{\K}$, hence we have a $\Pos$-congruence $r_0, r_1 : R \to K$ in $\K$ such that $Er_0$, $Er_1$ is the $\Pos$-kernel pair of $e$.
	Observe the following commutative triangle
	\[
	\begin{tikzcd}
	\K \ar[rr, "E"] \ar[rd, swap, "{\K(G,\blank)}"] & & \SigmaPos \ar[ld, "U_\Sigma"] \\
	& \Pos &
	\end{tikzcd}
	\]
	Since $U_\Sigma$ creates coinserters of $\Pos$-congruences (Proposition~\ref{prop:vars-eff-subc}), the fact that $e$ is the coinserter of $Er_0$, $Er_1$ in $\SigmaPos$ implies that it is the coinserter of $\K(G,r_0)$, $\K(G,r_1)$ in $\Pos$.
	Therefore $r_0$, $r_1$ is a $\Pos$-$G$-congruence.
	We derive below that the coinserter $k : K \to L$ of $r_0$, $r_1$ has the $\Pos$-kernel pair $r_0$, $r_1$.
	Since $E$ preserves (weighted limits, and thus) $\Pos$-kernel pairs, $Ek$ has the same $\Pos$-kernel pair as $e$, viz, $Er_0$, $Er_1$.
	The homomorphism $Ek$ is surjective because $G$ is a $\Pos$-regular projective and $k$ is a $\Pos$-regular epimorphism.
	Since $e$ and $Ek$ are surjective homomorphisms with the same $\Pos$-kernel pair, we conclude that $A \cong EL$ lies in $\ol{\K}$.
	
	To prove that $r_0$, $r_1$ is a $\Pos$-kernel pair of $k$, we use the effectivity of $\Pos$-$G$-congruences.
	See Item~(2) in the proof of Corollary~\ref{cor:vars-eff-subc}.
	
	\end{description}

	\end{enumerate}

	\end{proof}

\end{document}